\documentclass[11pt]{article}

\usepackage[T1]{fontenc}
\usepackage[utf8]{inputenc}
\usepackage{lmodern}
\usepackage[margin=1in]{geometry}
\usepackage{amsmath,amssymb,amsthm}
\usepackage{array}
\usepackage{booktabs}
\usepackage{longtable}
\usepackage{microtype}
\usepackage[hidelinks]{hyperref}
\hypersetup{
  pdftitle={Skew and symmetric Hadamard matrices with a prescribed odd part},
  pdfauthor={Harshit Verma}}

\numberwithin{equation}{section}
\numberwithin{table}{section}

\theoremstyle{plain}
\newtheorem{theorem}{Theorem}[section]
\newtheorem{proposition}[theorem]{Proposition}
\newtheorem{lemma}[theorem]{Lemma}
\theoremstyle{definition}
\newtheorem{definition}[theorem]{Definition}
\newtheorem{example}[theorem]{Example}
\newtheorem{problem}[theorem]{Problem}
\theoremstyle{remark}
\newtheorem{remark}[theorem]{Remark}

\newcommand{\Z}{\mathbb{Z}}
\newcommand{\F}{\mathbb{F}}
\newcommand{\one}{\mathbf{1}}
\newcommand{\tr}{^{\mathsf T}}
\newcommand{\wt}{\operatorname{wt}}
\newcommand{\circm}{\operatorname{circ}}
\newcommand{\supp}{\operatorname{supp}}
\newcommand{\HH}{\mathsf{H}}
\newcommand{\KK}{\mathsf{K}}
\newcommand{\BB}{\mathsf{B}}
\newcommand{\UU}{\mathsf{U}}
\newcommand{\PP}{\mathsf{P}}
\newcommand{\CC}{\mathsf{C}}
\newcommand{\FF}{\mathsf{F}}
\newcommand{\file}[1]{\texttt{#1}}
\newcommand{\entry}[3]{$#1$ & $#2\, #3$}
\renewcommand{\pmod}[1]{\nobreak\mkern8mu(\mathrm{mod}\mkern6mu#1)}

\title{Skew and symmetric Hadamard matrices\\ with a prescribed odd part}
\author{Harshit Verma\\[2pt] {\normalsize Yale University}}
\date{}

\begin{document}
\maketitle

\begin{abstract}
We prove Seberry's conjecture from 1978 that for every odd number $v$ there is a skew Hadamard
matrix of order $2^tv$ for some $t$. Every $t\ge8w$ works, where $w$ is the number of ones in the
binary expansion of $(v-1)/2$, and the matrix can be chosen amicable with a symmetric Hadamard
matrix of the same order. The construction uses four matrices of order $16$ and Golay sequences.
For symmetric matrices alone, where existence for some $t$ is due to Kolpakov, $t\ge2w+1$
suffices. We also construct symmetric Hadamard matrices of order $6(q+1)$ for every prime power
$q\equiv3\pmod4$, and of $79$ orders below $10\,000$ that, to the best of our knowledge, were
open. The main theorems have been formalized in Lean.
\end{abstract}

\section{Introduction}\label{sec:intro}

A \emph{Hadamard matrix} of order $n$ is an $n\times n$ matrix $H$ with entries $\pm1$ and
$HH\tr=nI$. Its order is $1$, $2$ or a multiple of $4$, and the Hadamard conjecture states that
every multiple of $4$ occurs. A Hadamard matrix is called \emph{skew} if $H+H\tr=2I$, and
\emph{symmetric} if $H\tr=H$. Paley \cite{Pal33} constructed skew Hadamard matrices of order $q+1$
for all prime powers $q\equiv3\pmod4$ and symmetric ones of order $2(q+1)$ for all prime powers
$q\equiv1\pmod4$. Skew Hadamard matrices are an ingredient of many recursive constructions, and for
$n\ge4$ those of order $n$ are equivalent to doubly regular tournaments with $n-1$ vertices
\cite{RB72}. It is conjectured that skew and symmetric Hadamard matrices also exist for every order
divisible by $4$. According to the recent survey \cite{DKKOS}, the smallest undecided orders are
$404$ for skew and $428$ for symmetric matrices. Whenever we call an order open, we refer to Table~6
in the first version of this survey.

\subsection{Skew matrices}

From a skew or symmetric Hadamard matrix of order $n$ one easily obtains one of order $2n$. It
is therefore natural to fix an odd number $v$ and to ask for matrices of order $2^tv$ for all
sufficiently large $t$. Seberry \cite[Theorem~11]{Wal76} proved in 1976 that ordinary Hadamard
matrices of these orders exist, with a bound for $t$ that is roughly $2\log_2v$. For improvements and
related results see \cite{Cra95,Kol26,dL09} and the overview in \cite[Section~5.5]{EKLO}. In
\cite[p.~255]{Seb78} Seberry conjectured that skew matrices exist as well: for every odd number $v$
there is a skew Hadamard matrix of order $2^tv$ for some $t$. The conjecture is listed as Problem~2
in \cite{DKKOS}. It is weaker than the conjecture mentioned above, which asserts that one can always
take $t=2$.

Paley's matrices settle the case that $2^tv-1$ is a prime power for some $t\ge2$, but for some odd
numbers, for example for $v=509203$, this never happens \cite[Theorem~13]{CP}. Kline \cite{Kli26}
recently constructed skew Hadamard matrices of order $2^tv$ with explicit exponents for all prime
powers $v$ with $v\equiv3,5\pmod8$ or $v\equiv7\pmod{16}$. Two earlier announcements are known to
us, for which we have not found a published proof. According to a note added in proof to
\cite{SM10}, de Launey had indicated to Seberry in February 2010 that he had found an asymptotic
existence theorem for skew Hadamard matrices; the theorem is not stated there. In 2025
{\DJ}okovi\'c and Seberry announced, as joint work with Bahmanian, that the conjecture is true for
all prime powers $v$ with $v\equiv3\pmod4$ or $v\equiv5\pmod8$; see \cite{DS25} and
\cite[Section~6]{Kli26}. Our first theorem confirms the conjecture for all odd~$v$.

Two square matrices $M$ and $N$ of the same order are called \emph{amicable} if
$MN\tr=NM\tr$. Let $\wt(a)$ denote the number of ones in the binary expansion of a
nonnegative integer $a$.

\begin{theorem}\label{thm:main-skew}
Let $a\ge0$ be an integer and $v=2a+1$. For every $t\ge8\wt(a)-4(a\bmod2)$ there are a
skew Hadamard matrix and a symmetric Hadamard matrix of order $2^tv$ which are amicable.
\end{theorem}

Since $\wt(a)\le\log_2(a+1)$, the condition holds for all $t\ge8\log_2(a+1)$. If one is only
interested in the conjecture, and not in the size of $t$, then the proof is very short; see
Remark~\ref{rem:short}. For many numbers $v$ smaller exponents are possible. In
Section~\ref{sub:exponents} we obtain all $t\ge16$ for the prime $v=1103$, for which no exponent for
skew matrices is recorded in \cite{DKKOS}, and all $t\ge20$ for $v=509203$, compared with $t=38$ in \cite{Kli26}.

Amicable pairs are useful because they can be multiplied with each other and with arbitrary skew
Hadamard matrices; see Lemma~\ref{lem:product}. They were known, for instance, for all orders
$2^t\prod_i(q_i+1)$ with prime powers $q_i\equiv3\pmod4$; see \cite[Section~2.1]{DKKOS}. Problem~5 of
\cite{DKKOS} asks whether they exist for every order divisible by $4$.

\subsection{Symmetric matrices}

Kolpakov \cite{Kol26} showed recently that for every odd $v$ there is a symmetric Hadamard matrix
of order $2^tv$ for some $t$. If only a symmetric matrix is wanted, the blocks in the proof of
Theorem~\ref{thm:main-skew} can be replaced by much smaller ones, and we obtain the following explicit
bound.

\begin{theorem}\label{thm:main-sym}
Let $a\ge0$ be an integer and $v=2a+1$. For every $t\ge2\wt(a)-(a\bmod2)+1$ there is a
symmetric Hadamard matrix of order $2^tv$.
\end{theorem}

The second source of symmetric matrices is a product construction. The Kronecker product of symmetric
Hadamard matrices of orders $28$ and $68$ has order $1904$. We start instead with symmetric
\emph{quaternary} Hadamard matrices of orders $14$ and $34$, whose entries lie in $\{1,-1,i,-i\}$, and
only their product is replaced by a real matrix of twice the order. In this way we obtain a symmetric Hadamard matrix of
order $2\cdot14\cdot34=952$. The same idea works for any number of factors.

\begin{theorem}\label{thm:main-products}
Let $q_1,\dots,q_k$ be odd prime powers, and put $d_i=q_i+1$ if $q_i\equiv1\pmod4$ and
$d_i=(q_i+1)/2$ if $q_i\equiv3\pmod4$. Then there is a symmetric Hadamard matrix of order
$2d_1d_2\cdots d_k$. In particular, there is a symmetric Hadamard matrix of order $6(q+1)$
for every prime power $q\equiv3\pmod4$.
\end{theorem}

Of the $183$ multiples of $8$ up to $10\,000$
that are open for symmetric matrices, we obtain $79$. They are listed in Tables~\ref{tab:masks}
and~\ref{tab:products}, and the smallest one is $952$. Seventy of them are products, where $57$ need
only the factors in Theorem~\ref{thm:main-products} and $13$ involve sporadic factors, such as the
symmetric conference matrix of order $86$ from our earlier paper \cite{Ver26b}. Eleven orders, two of
which are also products, come from the method of Theorem~\ref{thm:main-sym} with sequences that are
chosen individually. We do not settle any of the open orders up to $10\,000$ for skew Hadamard
matrices.

\subsection{Method}

Theorems~\ref{thm:main-skew} and~\ref{thm:main-sym} are proved in the same way. The matrix that we
want is written as a $v\times v$ array of blocks, and the block in position $(x,y)$ depends only on
$y-x$ modulo $v$. The blocks are taken from a family of matrices which anticommute in a prescribed
manner, so that all unwanted products cancel when the rows of the array are multiplied. If every pair
$\pm i$ of nonzero residues has its own block, this already proves Seberry's conjecture. For smaller
exponents we use the same block for many residues. Its positions and signs are then described by a
ternary function on $\Z/v$, which we call a mask, and suitable masks are obtained from Golay pairs and
similar sequences. For amicable pairs the blocks are built from four matrices of order $16$, and every
mask contributes a factor $16$ to the order. For symmetric matrices they are built from matrices of
order $2$, and a mask contributes only a factor $2$.

Complementary sequences are also used in earlier proofs of asymptotic existence, where they are
combined with signed groups \cite{Cra95} or with families of anti-amicable or anticommuting matrices
\cite{GK14,Kol26}. The new ingredient is the family of blocks in Lemma~\ref{lem:blocks}, which yields a
skew and a symmetric matrix at the same time.

Theorem~\ref{thm:main-skew} is proved in Section~\ref{sec:skew} and the other two theorems in
Section~\ref{sec:symmetric}. Section~\ref{sec:verification} describes how the finite computations can be
repeated and which results have been formalized in Lean, and Section~\ref{sec:questions} contains some
questions.

\section{Preliminaries}\label{sec:prelim}

\subsection{Amicable pairs and their products}\label{sub:pairs}

We write $I_n$ for the identity matrix of order $n$ and omit the index when the size is clear. A
\emph{sign matrix} is a matrix with all entries $\pm1$, and a matrix or function is called
\emph{ternary} if its values lie in $\{0,1,-1\}$. The Kronecker product $A\otimes B$ is the block
matrix with the blocks $A_{xy}B$.

The skew Hadamard matrices of order $n$ are the matrices $I+S$, where $S$ is skew-symmetric with
entries $\pm1$ off the diagonal and $S^2=-(n-1)I$. By an \emph{amicable pair} of order $n$ we mean
a skew Hadamard matrix $I+S$ and a symmetric Hadamard matrix $W$, both of order $n$, which are
amicable. Since $(I+S)W\tr=W+SW$ and $W(I+S)\tr=W-WS$, two such matrices are amicable if and only
if $SW=-WS$. Thus $S$ and $W$ define an amicable pair of order $n$ if and only if $I+S$ and $W$
are sign matrices of order $n$ with
\begin{equation}\label{eq:pair}
 S\tr=-S,\qquad W\tr=W,\qquad S^2=-(n-1)I,\qquad W^2=nI,\qquad SW+WS=0 .
\end{equation}

We shall often use the matrices
\begin{equation}\label{eq:small}
 \HH=\begin{pmatrix}1&1\\1&-1\end{pmatrix},\qquad
 \BB=\begin{pmatrix}1&-1\\-1&-1\end{pmatrix},\qquad
 \KK=\begin{pmatrix}0&1\\-1&0\end{pmatrix}.
\end{equation}
They satisfy $\HH^2=\BB^2=2I$ and $\KK^2=-I$, and they anticommute in pairs. In particular, $I+\KK$
and $\HH$ form an amicable pair of order $2$. The following lemma contains two known product
constructions. For the first one see \cite[Theorem~3]{DKKOS} and the references given there. The second
one, for two amicable pairs, is contained in \cite{Wal71}.

\begin{lemma}\label{lem:product}
Let $I+S$ be a skew Hadamard matrix of order $h$, and let $I+T$ and $W$ be an amicable pair of
order $n$. Then $I+S\otimes W+I_h\otimes T$ is a skew Hadamard matrix of order $hn$. If there is
also a matrix $V$ such that $I+S$ and $V$ form an amicable pair, then this skew matrix and
$V\otimes W$ form an amicable pair of order $hn$. In particular, an amicable pair of order $n$
gives amicable pairs of all orders $2^kn$ with $k\ge0$.
\end{lemma}

\begin{proof}
Put $S'=S\otimes W+I_h\otimes T$. The diagonal blocks of $I+S'$ are equal to $I+T$, and all other
blocks are $\pm W$, so that $I+S'$ is a sign matrix. Clearly $S'$ is skew-symmetric, and since
$TW=-WT$ we find
\[
  S'^2=S^2\otimes W^2+I\otimes T^2+S\otimes(WT+TW)=-(h-1)nI-(n-1)I=-(hn-1)I .
\]
In the second case $W'=V\otimes W$ is a symmetric sign matrix with $W'^2=hnI$, and
\[
  S'W'+W'S'=(SV+VS)\otimes W^2+V\otimes(TW+WT)=0 .
\]
The last assertion follows by repeated application with the amicable pair $I+\KK$, $\HH$.
\end{proof}

\subsection{Functions and sequences}\label{sub:sequences}

Let $G$ be the group $\Z$ of integers or one of the groups $\Z/v$. We consider integer-valued
functions on $G$, with finite support if $G=\Z$, and multiply them by convolution,
\[
   (fg)(x)=\sum_{y\in G}f(y)\,g(x-y).
\]
This product is commutative and associative. Its identity is the function $\delta$ with
$\delta(0)=1$ and $\delta(x)=0$ for $x\ne0$. We put $f^*(x)=f(-x)$ and write $\supp f$ for the set
of all $x$ with $f(x)\ne0$. The \emph{autocorrelation} of a list $f_1,\dots,f_r$ of functions is
the function
\[
   \sum_{i=1}^rf_if_i^*,\qquad\text{whose value at $z$ is}\qquad
   \sum_{i=1}^r\sum_{x\in G}f_i(x)f_i(x+z).
\]
It does not change if one of the functions is negated or translated. Reducing a function on $\Z$
modulo $v$, that is, replacing it by the function $x\mapsto\sum_{y\equiv x}f(y)$ on $\Z/v$,
respects convolution and the operation $f\mapsto f^*$. Hence if a list of functions on $\Z$ has
autocorrelation $c\delta$, then so does the list of their reductions modulo $v$.

For a function $f$ on $\Z/v$ let $\circm(f)$ be the circulant matrix with rows and columns indexed
by $\Z/v$ and with entry $f(y-x)$ in position $(x,y)$. Then
\begin{equation}\label{eq:circ}
 \circm(f)\circm(g)=\circm(fg),\qquad \circm(f)\tr=\circm(f^*),
\end{equation}
and in particular all these matrices commute with each other.

A \emph{sequence} of length $n$ is a function on $\Z$ that vanishes outside $\{0,1,\dots,n-1\}$,
and a \emph{sign sequence} of length $n$ is one whose values at these $n$ points are $\pm1$. We
need three types of sequences.

A \emph{Golay pair} of length $g$ consists of two sign sequences $x,y$ of length $g$ with
$xx^*+yy^*=2g\delta$. Golay pairs are known for all lengths $2^i10^j26^k$ with $i,j,k\ge0$
\cite{Gol61,Gol62,Tur74}; we call these numbers \emph{Golay lengths}. The powers of two are sufficient
for Theorems~\ref{thm:main-skew} and~\ref{thm:main-sym}. In this case one starts from $x=y=(1)$
and repeatedly replaces $(x,y)$ by the two concatenations $(x\,|\,y)$ and $(x\,|\,{-y})$.

\emph{Base sequences} of lengths $m,m,n,n$ are four sign sequences $A,B,C,D$ of these lengths with
autocorrelation $2(m+n)\delta$.

\emph{$T$-sequences} of length $n$ are four ternary sequences of length $n$ with autocorrelation
$n\delta$ such that exactly one of them is nonzero at every point of $\{0,\dots,n-1\}$. Base
sequences of lengths $m,m,n,n$ give $T$-sequences of length $m+n$: take $\frac12(A+B)$ and
$\frac12(A-B)$ on the first $m$ positions, and $\frac12(C+D)$ and $\frac12(C-D)$ on the last $n$
positions. In the same way a Golay pair $x,y$ gives the two ternary sequences $\frac12(x+y)$ and
$\frac12(x-y)$, whose supports partition $\{0,\dots,g-1\}$ and whose autocorrelation is $g\delta$.
Finally, the length of $T$-sequences $A,B,C,D$ can be doubled. If $0$ stands for the zero sequence of
length $n$, then the concatenations
\begin{equation}\label{eq:double}
 (A+B\,|\,0),\qquad (C+D\,|\,0),\qquad (0\,|\,A-B),\qquad (0\,|\,C-D)
\end{equation}
are $T$-sequences of length $2n$, because $(A+B)(A+B)^*+(A-B)(A-B)^*=2AA^*+2BB^*$.

Lists of ternary sequences whose supports partition an interval are printed as a single word. The
letters \texttt{A}, \texttt{B}, \texttt{C}, \texttt{D} stand for the first, second, third and
fourth sequence, an upper case letter means the value $+1$, and a lower case letter the value
$-1$. For example, the word \texttt{AAbB} of length four describes the sequences $(1,1,0,0)$ and
$(0,0,-1,1)$.

\section{Amicable pairs with a prescribed odd part}\label{sec:skew}

We start with four matrices of order $16$ and use them for $v=3$, where the idea of the proof of
Theorem~\ref{thm:main-skew} is visible in a $3\times3$ array of blocks.

\subsection{Four matrices of order 16}\label{sub:seeds}

Let $\UU,\PP,\CC,\FF$ be the matrices of order $16$ in Table~\ref{tab:seeds}.

\begin{table}[!ht]
\centering
\small
\microtypesetup{protrusion=false}
\begin{tabular}{@{}l@{}}
\begin{minipage}{370pt}
\begin{verbatim}
       U                 P                 C                 F
.+++++++++++++-+  --+++++---+++-++  -+++--++++-++--+  ++-+++++-+-++++-
-.-+-+-++--++-++  -+---++-++++-+++  +++-+-+--++-++-+  +-+--++++++-+-+-
-+.--++-+-+-+---  +-+--++++---++++  ++++-+--+++-+-+-  -+---++--++-++-+
--+.--++++-+----  +---+-+-++-++-+-  +-++++++++++-+--  +--+-+--+---++--
-+++.---+++---++  +--+-+---+-+++-+  -+-++++-+---++--  +---+-+-++++-+--
---++.+-+----+-+  +++-++--+--+---+  --+++---++---+++  ++++--+-+-++++++
-+--+-.+-+--+--+  ++++--+----+-++-  ++-++--++-++++++  +++-++--++---+++
--+-++-.++--+++-  --+-----+-++++--  +--+--+-+-+----+  ++-----+--+--++-
------+-.+++++++  -+++-+-+++-++-+-  +-++++++----+-++  +-+----++-+---+-
-++--+---.-+-+-+  -+-++---+---++++  ++++-+-----+-+-+  ---+-+-+----+---
-+-+-+++-+.--++-  ++-----+--+++-++  -+++--++--+--++-  +--+--+-+-++++--
--+-++++--+.--++  ++-++++++-++++--  +--+--+--+-++++-  -+++--++--+++-++
---+++---+++.---  +-+++--+++++-+++  +++-+-+-+--+--+-  ----+-++-+++----
-++++-+----++.+-  -++-+-++-+-+++-+  -+-++++--+++--++  -+--------+--+-+
+-++-++--+--+-.+  ++++--+-+++-+--+  --+--++-+-++++++  --+++---+--+---+
--++---+--+-++-.  +++-++---++-+++-  ++---+++++---+++  ++-++--+---+-++-
\end{verbatim}
\end{minipage}
\end{tabular}
\caption{The matrices $\UU,\PP,\CC,\FF$ of order $16$, with $+$
for $1$, $-$ for $-1$ and a dot for $0$.}
\label{tab:seeds}
\end{table}

\begin{lemma}\label{lem:seeds}
The matrices $I+\UU$, $\PP$, $\CC$ and $\FF$ are sign matrices, $\UU$ is skew-symmetric, $\PP$ and
$\CC$ are symmetric, and
\begin{gather}
 \UU^2=-15I,\qquad \PP^2=\CC^2=16I,\qquad
 \FF^2=0,\qquad \FF\FF\tr+\FF\tr\FF=32I, \label{eq:seed1}\\
 \PP\CC=\CC\PP,\qquad \PP\FF=\FF\PP, \label{eq:seed2}\\
 \UU\PP=-\PP\UU,\qquad \UU\CC=-\CC\UU,\qquad
 \UU\FF=-\FF\UU,\qquad \CC\FF=-\FF\CC. \label{eq:seed3}
\end{gather}
\end{lemma}

\begin{proof}
These are finitely many identities between explicit integer matrices, and they are verified by
multiplication.
\end{proof}

The matrices were found by a computer search. For $\UU$ and $\FF$ we used the form
\[
 \UU=\begin{pmatrix}Q&X_1\\-X_1&Q\end{pmatrix},\qquad
 \FF=\begin{pmatrix}X_3&X_2\\-X_2&-\frac18X_1X_3X_1\end{pmatrix},
\]
where $I+Q$ is a skew Hadamard matrix of order $8$ and $X_1,X_2,X_3$ are symmetric Hadamard matrices
that anticommute with $Q$. If $X_1$ anticommutes with $X_2$, if $X_3$ commutes with $X_1X_2$, and if
$\frac18X_1X_3X_1$ is a sign matrix, then $\UU$ and $\FF$ satisfy all relations of the lemma in which
only these two matrices occur. Suitable matrices $\PP$ and $\CC$ were then found by solving the
linear equations among the remaining relations and testing the other ones.

By transposition, the relations in \eqref{eq:seed2} and \eqref{eq:seed3} remain valid if $\FF$ is
replaced by $\FF\tr$. The matrix $\FF$ plays the central role. Since $\FF^2=0$ while
$\FF\FF\tr+\FF\tr\FF$ is a scalar matrix, the symmetric matrix $\FF+\FF\tr$ has square $32I$ and
the skew-symmetric matrix $\FF-\FF\tr$ has square $-32I$. This is what allows the same data to
produce a symmetric and a skew matrix at the same time.

The order $16$ cannot be replaced by a smaller power $d$ of two. For $d=1$ this is clear from $\FF^2=0$,
and for $d=2,4,8$ an exhaustive search shows that there are no sign matrices $I+\UU$ and $\FF$ of
order $d$ such that $\UU$ is skew-symmetric with $\UU^2=-(d-1)I$, $\FF^2=0$,
$\FF\FF\tr+\FF\tr\FF=2dI$ and $\UU\FF=-\FF\UU$.

\subsection{The case \texorpdfstring{$v=3$}{v=3}}\label{sub:three}

Consider the two matrices
\begin{equation}\label{eq:three}
 S=\begin{pmatrix}\UU&\FF&-\FF\tr\\-\FF\tr&\UU&\FF\\\FF&-\FF\tr&\UU\end{pmatrix},\qquad
 W=\begin{pmatrix}\CC&\FF&\FF\tr\\\FF\tr&\CC&\FF\\\FF&\FF\tr&\CC\end{pmatrix}
\end{equation}
of order $48$, written as arrays of blocks of order $16$. It is clear that $I+S$ and $W$ are sign
matrices, that $S$ is skew-symmetric, and that $W$ is symmetric. We multiply the arrays in order to
compute $S^2$, $W^2$ and $SW+WS$. The products of $\UU$ or $\CC$ with $\FF$ or $\FF\tr$ cancel in
pairs, because $\UU$ and $\CC$ anticommute with $\FF$ and $\FF\tr$. Outside the diagonal there
remain only multiples of $\FF^2$ and $(\FF\tr)^2$, and these vanish. The diagonal blocks are
\[
 \UU^2-(\FF\FF\tr+\FF\tr\FF)=-47I,\qquad \CC^2+(\FF\FF\tr+\FF\tr\FF)=48I
\]
for $S^2$ and $W^2$, and for $SW+WS$ they are equal to $\UU\CC+\CC\UU=0$, since the terms with
$\FF\FF\tr$ and $\FF\tr\FF$ cancel. Therefore $I+S$ and $W$ form an amicable pair of order
$48=2^4\cdot3$.

For $v=2a+1$ there are $a$ pairs $\pm i$ of nonzero residues instead of one. We then need several
matrices $L_i$ in the place of $\FF$. All unwanted products cancel as before if $L_i$ anticommutes
with $L_j$ and $L_j\tr$ for $i\ne j$. We obtain such matrices as Kronecker products, and this is
where the matrix $\PP$ is needed.

\subsection{Anticommuting blocks}\label{sub:blocks}

\begin{lemma}\label{lem:blocks}
For every $r\ge0$ there are matrices $N,E,L_1,\dots,L_r$ of order $D=16^r$ with the following
properties.
\begin{enumerate}
\item[\textup{(a)}] The matrices $I+N$, $E$ and $L_1,\dots,L_r$ are sign matrices, $N$ is
skew-symmetric and $E$ is symmetric.
\item[\textup{(b)}] $N^2=-(D-1)I$, $E^2=DI$, and $L_i^2=0$ and $L_iL_i\tr+L_i\tr L_i=2DI$ for
all $i$.
\item[\textup{(c)}] $N$ anticommutes with $E$. Both $N$ and $E$ anticommute with $L_i$ and
$L_i\tr$ for all $i$, and $L_i$ anticommutes with $L_j$ and $L_j\tr$ for all $i\ne j$.
\end{enumerate}
\end{lemma}

\begin{proof}
We use induction on $r$. For $r=0$ we take $N=(0)$ and $E=(1)$. Suppose that the matrices
$N,E,L_1,\dots,L_r$ of order $D=16^r$ have been found. We claim that the $r+3$ matrices
\begin{equation}\label{eq:recursion}
\begin{aligned}
 \widetilde N&=\UU\otimes I+\PP\otimes N,&\qquad \widetilde L_1&=\FF\otimes E,\\
 \widetilde E&=\CC\otimes E,&\widetilde L_{i+1}&=\PP\otimes L_i\qquad(1\le i\le r)
\end{aligned}
\end{equation}
of order $16D$ have the required properties for $r+1$.

(a) We regard $\widetilde N$ as an array of blocks of order $D$. Since $\UU$ has zero diagonal, the
diagonal blocks of $I+\widetilde N$ are $I\pm N$, and the other blocks are $\pm I\pm N$. All of them
are sign matrices, because $N$ has zero diagonal and entries $\pm1$ elsewhere. The remaining
statements are clear.

(b) The two summands of $\widetilde N$ anticommute, so that
\[
  \widetilde N^2=\UU^2\otimes I+\PP^2\otimes N^2=-15I-16(D-1)I=-(16D-1)I .
\]
Moreover $\widetilde E^2=\CC^2\otimes E^2=16DI$, $\widetilde L_1^2=\FF^2\otimes E^2=0$ and
\[
  \widetilde L_1\widetilde L_1\tr+\widetilde L_1\tr\widetilde L_1
   =(\FF\FF\tr+\FF\tr\FF)\otimes E^2=32DI .
\]
The statements about $\widetilde L_2,\dots,\widetilde L_{r+1}$ follow from $\PP^2=16I$.

(c) Two Kronecker products anticommute if their factors anticommute in one position and commute
in the other. This applies to every pair that has to be considered, as follows. The matrix
$\widetilde E$ anticommutes with the first summand of $\widetilde N$ because $\CC$ and $\UU$
anticommute, and with the second one because $E$ and $N$ do. Similarly, $\widetilde L_1$
anticommutes with the two summands of $\widetilde N$ because of the pairs $\FF,\UU$ and $E,N$, and
$\widetilde L_{i+1}$ because of the pairs $\PP,\UU$ and $L_i,N$. Next, $\widetilde E$ anticommutes
with $\widetilde L_1$ because of $\CC,\FF$, and with $\widetilde L_{i+1}$ because of $E,L_i$.
Finally, $\widetilde L_1$ anticommutes with $\widetilde L_{i+1}$ because of $E,L_i$, and
$\widetilde L_{i+1}$ with $\widetilde L_{j+1}$ because of $L_i,L_j$. In each case the factors in the
other position commute. The same arguments apply if some of these matrices are transposed.
\end{proof}

Explicitly, the recursion \eqref{eq:recursion} gives $E=\CC^{\otimes r}$ and
\[
  N=\sum_{i=1}^r\PP^{\otimes(i-1)}\otimes\UU\otimes I^{\otimes(r-i)},\qquad
  L_i=\PP^{\otimes(i-1)}\otimes\FF\otimes\CC^{\otimes(r-i)} .
\]
The matrices $L_i/\sqrt{2D}$ and their transposes satisfy the canonical anticommutation relations of
mathematical physics, and the formula for $L_i$ is a version of the Jordan--Wigner
transformation~\cite{JW28}.

\subsection{Masks}\label{sub:masks}

We now describe how the blocks $L_i$ are distributed over a $v\times v$ array. Since every block costs
a factor $16$ in the order, the same block should be used for many of the $a$ pairs $\pm i$ of nonzero
residues.

\begin{definition}\label{def:masks}
Let $v=2a+1$ be an odd positive integer. Ternary functions $b_1,\dots,b_r$ on
$\Z/v$ are called \emph{masks} for $v$ if they vanish at $0$, if every nonzero
element of $\Z/v$ lies in exactly one of the $2r$ sets $\supp b_i$,
$-\supp b_i$, and if $\sum_{i=1}^r b_ib_i^*=a\delta$.
\end{definition}

For $v=1$ the empty list is a list of masks, with $r=0$. In general the simplest masks are the $a$
functions $\delta_1,\dots,\delta_a$, where $\delta_i$ has the value $1$ at $i$ and vanishes
elsewhere. Indeed, the residues $1,\dots,a$ and their negatives are the nonzero elements of
$\Z/v$, and $\delta_i\delta_i^*=\delta$. Complementary sequences give much shorter lists.

\begin{lemma}\label{lem:masks}
Let $v=2a+1$.
\begin{enumerate}
\item[\textup{(a)}] Let $s_1,\dots,s_r$ be ternary sequences of length $a$ such
that exactly one of them is nonzero at each of the positions $0,\dots,a-1$, and
let their autocorrelation be $a\delta$. Then the functions $b_i$ with
$b_i(x)=s_i(x-1)$ for $1\le x\le a$, and $b_i(x)=0$ otherwise, are masks for $v$.
\item[\textup{(b)}] Let $a=g_1+\dots+g_k$ be a sum of Golay lengths, and let $e$ be the number of
summands that are equal to $1$. Then there are $2k-e$ masks for $v$. In particular, there are
$2\wt(a)-(a\bmod2)$ masks for $v$.
\item[\textup{(c)}] If there are $T$-sequences of length $a$, then there are
four masks for $v$.
\end{enumerate}
\end{lemma}

\begin{proof}
(a) The residues $1,\dots,a$ and their negatives are the nonzero elements of
$\Z/v$, each taken once. The condition on the autocorrelation is preserved by
the translation and by the reduction modulo $v$.

(b) Divide $\{0,\dots,a-1\}$ into consecutive intervals of lengths $g_1,\dots,g_k$. On an interval
of length $g>1$ we use the two ternary sequences $\frac12(x+y)$ and $\frac12(x-y)$, where $x,y$ is
a Golay pair of length $g$ placed on that interval. Their supports partition the interval, and they
contribute $g\delta$ to the autocorrelation. On an interval of length $1$ a single sequence with the
value $1$ is sufficient. Together these are $2k-e$ sequences, to which (a) applies. For the last
statement we use the binary expansion of $a$.

(c) This is a special case of (a).
\end{proof}

\subsection{The construction}\label{sub:construction}

\begin{theorem}\label{thm:skew-masks}
If there are $r$ masks for the odd number $v$, then there is an amicable pair of
order $2^tv$ for every $t\ge4r$.
\end{theorem}

\begin{proof}
By Lemma~\ref{lem:product} it is enough to consider $t=4r$. Let $v=2a+1$ and $D=16^r$, let
$N,E,L_1,\dots,L_r$ be the matrices of Lemma~\ref{lem:blocks}, let $b_1,\dots,b_r$ be masks for
$v$, and put $R_i=\circm(b_i)$. We define
\begin{equation}\label{eq:SW}
   Y=\sum_{i=1}^rR_i\otimes L_i,\qquad
   S=I_v\otimes N+Y-Y\tr,\qquad W=I_v\otimes E+Y+Y\tr .
\end{equation}
For $v=3$ and $b_1=\delta_1$ these are the matrices \eqref{eq:three}.

Clearly $S$ is skew-symmetric and $W$ is symmetric. We regard both as $v\times v$ arrays of blocks
of order $D$. The diagonal blocks of $I+S$ and $W$ are $I+N$ and $E$. Let $x\ne y$. By the
definition of masks exactly one of the $2r$ numbers $b_i(y-x)$, $b_i(x-y)$ is nonzero. Hence the
block of $S$ in position $(x,y)$ is $\pm L_i$ or $\pm L_i\tr$ for a single $i$, and the same is
true for $W$. Thus $I+S$ and $W$ are sign matrices.

The circulant matrices $R_i$ and their transposes commute with each other, and
$\sum_iR_iR_i\tr=\circm\bigl(\sum_ib_ib_i^*\bigr)=aI$. Therefore Lemma~\ref{lem:blocks} gives
\begin{align*}
 Y^2&=\sum_iR_i^2\otimes L_i^2
     +\sum_{i<j}R_iR_j\otimes(L_iL_j+L_jL_i)=0,\\
 YY\tr+Y\tr Y&=\sum_{i,j}R_iR_j\tr\otimes(L_iL_j\tr+L_j\tr L_i)
     =\sum_iR_iR_i\tr\otimes2DI=2aDI .
\end{align*}
Since $N$ and $E$ anticommute with each other and with all $L_i$ and $L_i\tr$, we
obtain
\begin{align*}
 S^2&=I_v\otimes N^2+(Y-Y\tr)^2=-(D-1)I-2aDI=-(Dv-1)I,\\
 W^2&=I_v\otimes E^2+(Y+Y\tr)^2=DI+2aDI=DvI,\\
 SW+WS&=(Y-Y\tr)(Y+Y\tr)+(Y+Y\tr)(Y-Y\tr)=2Y^2-2(Y\tr)^2=0 .
\end{align*}
By \eqref{eq:pair} the matrices $I+S$ and $W$ form an amicable pair of order $Dv=2^{4r}v$.
\end{proof}

\begin{proof}[Proof of Theorem~\ref{thm:main-skew}]
By Lemma~\ref{lem:masks}(b) there are $r=2\wt(a)-(a\bmod2)$ masks for $v$, and
$4r=8\wt(a)-4(a\bmod2)$.
\end{proof}

\begin{remark}\label{rem:short}
The masks $\delta_1,\dots,\delta_a$ show that there is an amicable pair of order $2^{4a}v$. This is
already sufficient for Seberry's conjecture, and the proof consists only of Lemmas~\ref{lem:seeds}
and~\ref{lem:blocks} and the computation above.
\end{remark}

\subsection{Smaller exponents}\label{sub:exponents}

By Theorem~\ref{thm:skew-masks} one should look for lists of masks that are as short as possible. If
$a$ is a Golay length, for example, then two masks suffice, and there are amicable pairs of order
$2^tv$ for all $t\ge8$. On the other hand, if we add up the values of both sides of the identity
$\sum_ib_ib_i^*=a\delta$ in Definition~\ref{def:masks}, we obtain
\begin{equation}\label{eq:squares}
 a=\sum_{i=1}^r\Bigl(\,\sum_{x\in\Z/v}b_i(x)\Bigr)^2 .
\end{equation}
Hence $r$ masks for $v$ can exist only if $a$ is a sum of $r$ squares.

Table~\ref{tab:exponents} contains some examples in which $v$ is prime, together with the exponents
given in \cite{DKKOS} for skew Hadamard matrices. For $v<2500$ these are taken from Table~6 of that
paper, which contains the least exponent $t$ such that a skew Hadamard matrix of order
$2^tv\le10\,000$ is known. If there is none, the entry is the smallest exponent provided by Paley's
matrices or by Kline's theorem. Writing $a$ as a sum of Golay lengths, we obtain smaller exponents
than these for $27$ primes $v<2500$, the first of which is~$401$.

\begin{table}[ht]
\centering
\begin{tabular}{@{}rrlccr@{}}
\toprule
$v$ & $a$ & masks from & $r$ & $4r$ & \cite{DKKOS}\\
\midrule
401 & 200 & 200 & 2 & 8 & 10\\
449 & 224 & 160 + 64 & 4 & 16 & 112\\
1103 & 551 & $T$-sequences & 4 & 16 & --\\
1601 & 800 & 800 & 2 & 8 & 14\\
2083 & 1041 & 1040 + 1 & 3 & 12 & 35\\
2237 & 1118 & 1040 + 52 + 26 & 6 & 24 & 230\\
509203 & 254601 & Example~\ref{ex:509203} & 5 & 20 & 38\\
\bottomrule
\end{tabular}
\caption{Examples of exponents. There are amicable pairs of order $2^tv$ for all $t\ge4r$. In the
third column a sum stands for a decomposition of $a$ into Golay lengths. The last column contains the
exponent given in \cite{DKKOS} for skew Hadamard matrices, and a dash means that none is given.}
\label{tab:exponents}
\end{table}

\begin{example}\label{ex:1103}
For skew matrices, Table~6 of \cite{DKKOS} gives no exponent if $v=1103$ or $v=2489$, because neither
Paley's matrices nor Kline's theorem provide one with $t\le1000$. For $2489=19\cdot131$ one can
multiply the known amicable pairs of orders $76=4\cdot19$ and $524=4\cdot131=523+1$ in
\cite[Table~3]{DKKOS}, and one obtains all $t\ge4$. The number $1103$, however, is a prime congruent to $15$ modulo $16$, to which
Kline's theorem does not apply. Here Theorem~\ref{thm:main-skew} gives $t\ge36$, and the best
decomposition of $a=551$ into Golay lengths gives $t\ge28$. Since $551=(2\cdot9+1)(15+14)$, there are
also $T$-sequences of this length. By a theorem of Yang \cite{Yan89} they can be composed from normal
sequences of length $9$ and base sequences of lengths $15,15,14,14$, and they are included in the
ancillary files. They provide four masks, and hence amicable pairs of order $2^t\cdot1103$ for all
$t\ge16$. Fewer masks are not possible by \eqref{eq:squares}, because $551\equiv7\pmod8$ is not a sum
of three squares.
\end{example}

\begin{example}\label{ex:509203}
The number $v=509203$ is singled out in \cite{DKKOS} because $2^tv-1$ is never a prime power, so that
Paley's matrices do not provide a skew Hadamard matrix of order $2^tv$ for any $t$. Kline
\cite{Kli26} constructed one with $t=38$. Here $a=254601=2\cdot127300+1$, and five masks suffice.
By \cite[Theorem~4]{Yan89}, base sequences of lengths $10,10,9,9$ and $34,34,33,33$ give four sign
sequences of length $19\cdot67=1273$ with autocorrelation $4\cdot1273\,\delta$. We divide them into
two pairs, and we multiply each pair by a Golay pair $x,y$ of length $100$ as follows. If $p,q$ is one
of the two pairs, we put $c=\frac12(p+q)$ and $d=\frac12(p-q)$ and take the sign sequences
\[
  x\otimes c+y\otimes d\qquad\text{and}\qquad y'\otimes c-x'\otimes d
\]
of length $127300$. Here $x'$ and $y'$ are $x$ and $y$ in reversed order, and $x\otimes c$ stands for
the concatenation of $x(0)c,\,x(1)c,\dots,x(99)c$. In the autocorrelation of the new pair the mixed
terms cancel, and what remains is $200(cc^*+dd^*)=100(pp^*+qq^*)$. Together the two new pairs have
autocorrelation $4\cdot127300\,\delta$. Their half sums and half differences, placed on two consecutive
intervals, and a single point satisfy the hypothesis of Lemma~\ref{lem:masks}(a). Consequently there
are amicable pairs of order $2^t\cdot509203$ for every $t\ge20$.
\end{example}

\begin{remark}\label{rem:bsc}
The base sequence conjecture would allow us to replace the exponent in Theorem~\ref{thm:main-skew} by a
constant. This conjecture \cite{Dok10} states that there are base sequences of lengths $n+1,n+1,n,n$
for all $n\ge0$, and it is known to hold for $n\le43$ \cite{Dok10,WZ25}. If it is true in general, then
there are $T$-sequences of all odd lengths, and by \eqref{eq:double} of all lengths, so that four
masks are sufficient for every odd $v$. Theorems~\ref{thm:skew-masks} and~\ref{thm:sym-masks} would
then give amicable pairs of order $2^tv$ for all odd $v$ and all $t\ge16$, and symmetric Hadamard
matrices of order $2^tv$ for all $t\ge5$.
\end{remark}

\section{Symmetric Hadamard matrices}\label{sec:symmetric}

\subsection{Symmetric matrices from masks}\label{sub:sym-masks}

If only the symmetric matrix $W$ in \eqref{eq:SW} is wanted, then the matrix $N$ is not needed, and the
remaining blocks can be constructed from the three anticommuting matrices $\HH$, $\BB$ and $\KK$ of
order $2$ in \eqref{eq:small}.

\begin{lemma}\label{lem:sym-blocks}
For every $r\ge0$ there are sign matrices $E,L_1,\dots,L_r$ of order $d=2^{r+1}$ with the following
properties. The matrix $E$ is symmetric with $E^2=dI$, and for all $i$ we have $L_i^2=0$ and
$L_iL_i\tr+L_i\tr L_i=2dI$. Moreover, $E$ anticommutes with $L_i$ and $L_i\tr$ for all $i$, and $L_i$
anticommutes with $L_j$ and $L_j\tr$ for all $i\ne j$.
\end{lemma}

\begin{proof}
We show by induction that there are in addition two symmetric sign matrices $X$ and $X'$ of order $d$
with $X^2=X'^2=dI$ and $XX'=-X'X$, such that $X$ anticommutes and $X'$ commutes with $E$ and with all
$L_i$ and $L_i\tr$. For $r=0$ we take $E=X'=\HH$ and $X=\BB$. Suppose that all these matrices have been
found for $r$. For $r+1$ we take
\[
  \HH\otimes E,\qquad \HH\otimes L_i\quad(1\le i\le r),\qquad
  L_{r+1}=I_2\otimes X+\KK\otimes X'=\begin{pmatrix}X&X'\\-X'&X\end{pmatrix},
\]
and we replace $X$ and $X'$ by $\BB\otimes X'$ and $\BB\otimes X$. The two summands of $L_{r+1}$
anticommute. The first one is symmetric with square $dI$, and the second one is skew-symmetric with
square $-dI$. Therefore $L_{r+1}^2=0$ and $L_{r+1}L_{r+1}\tr+L_{r+1}\tr L_{r+1}=4dI$. The other
relations follow from the induction hypothesis and from the fact that $\HH$, $\BB$ and $\KK$
anticommute in pairs. For example, $\KK\otimes X'$ anticommutes with $\HH\otimes E$ because of
$\KK\HH=-\HH\KK$ and $X'E=EX'$, whereas $\BB\otimes X$ commutes with $\KK\otimes X'$ because the
factors anticommute in both positions.
\end{proof}

\begin{theorem}\label{thm:sym-masks}
If there are $r$ masks for the odd number $v$, then there is a symmetric Hadamard
matrix of order $2^tv$ for every $t\ge r+1$.
\end{theorem}

\begin{proof}
The Kronecker product of a symmetric Hadamard matrix with $\HH$ is again one, and so it is enough to
consider $t=r+1$. Let $v=2a+1$ and $d=2^{r+1}$, let $b_1,\dots,b_r$ be masks for $v$, put
$R_i=\circm(b_i)$, and let
\begin{equation}\label{eq:W}
 W=I_v\otimes E+Y+Y\tr,\qquad Y=\sum_{i=1}^rR_i\otimes L_i,
\end{equation}
with the matrices of Lemma~\ref{lem:sym-blocks}. This is the matrix $W$ in \eqref{eq:SW} with smaller
blocks, and the proof of Theorem~\ref{thm:skew-masks} applies without change. It shows that $W$ is a
symmetric sign matrix and that $Y^2=0$ and $YY\tr+Y\tr Y=2adI$. Consequently
\[
 W^2=I_v\otimes E^2+(Y+Y\tr)^2=dI+2adI=dvI . \qedhere
\]
\end{proof}

\begin{proof}[Proof of Theorem~\ref{thm:main-sym}]
Combine Lemma~\ref{lem:masks}(b) with Theorem~\ref{thm:sym-masks}.
\end{proof}

If $R_i$ and $L_i$ are split into their symmetric and skew-symmetric parts, then \eqref{eq:W} becomes a
combination of circulant and anticommuting matrices of a kind that is also used by Ghaderpour and
Kharaghani \cite{GK14} for orthogonal designs and by Kolpakov \cite{Kol26} for symmetric Hadamard
matrices. In the formulation of \cite[Theorem~20]{DKKOS}, Kolpakov's result is as follows. Suppose that
there are $k$ pairs of sign sequences, of lengths $g_1,\dots,g_k$ with $g_1+\dots+g_k=a$, whose
autocorrelations add up to $2a\delta$. Then there are symmetric Hadamard matrices of order $2^tv$ for
all $t\ge8k+9$. The half sums and half differences of these pairs, placed on consecutive intervals, are
$2k$ masks by Lemma~\ref{lem:masks}(a), so that Theorem~\ref{thm:sym-masks} lowers the bound to
$t\ge2k+1$. A much better bound for
large $v$ is stated in \cite[Corollary~7]{Kol26}; asymptotic bounds are not the subject of this paper.

As an example, let $v=107$, which is the odd part of the smallest undecided order $428$. Here
$a=53=52+1$, and $52=2\cdot26$ is a Golay length. Three masks suffice, and we obtain symmetric
Hadamard matrices of order $2^t\cdot107$ for all $t\ge4$, whereas Theorem~\ref{thm:main-sym} gives
$t\ge8$. Table~\ref{tab:masks} contains the open orders up to $10\,000$ that we obtain in this way.
The nine words describing the masks are printed in Appendix~\ref{app:masks}. Those for $v=107$,
$209$, $513$ and $523$ come from Golay pairs of lengths $52$, $104$, $256$ and $260$. For $v=179$,
$251$, $283$ and $311$ we use the $T$-sequences of lengths $89$, $125$, $141$ and $155$ in the tables of
the Hadamard Matrix Explorer \cite{HME}, and for $v=269$ we double the $T$-sequences of length $67$
given there by means of \eqref{eq:double}.

\begin{table}[ht]
\centering
\begin{tabular}{@{}rrrrl@{}}
\toprule
$v$ & $a$ & $s$ & $r+1$ & symmetric orders\\
\midrule
107 & 53 & 10 & 4 & 1712, 3424, 6848\\
179 & 89 & 8 & 5 & 5728\\
209 & 104 & 4 & 3 & 1672\\
251 & 125 & 6 & 5 & 8032\\
269 & 134 & 8 & 5 & 8608\\
283 & 141 & 11 & 5 & 9056\\
311 & 155 & 26 & 5 & 9952\\
513 & 256 & 4 & 3 & 4104\\
523 & 261 & 7 & 4 & 8368\\
\bottomrule
\end{tabular}
\caption{Symmetric Hadamard matrices from $r$ masks for $v=2a+1$. The column $s$
gives the exponent of two recorded for symmetric matrices with odd part $v$ in
\cite[Table~6]{DKKOS}, and $r+1$ is the exponent obtained here.}
\label{tab:masks}
\end{table}

\subsection{Products of symmetric quaternary matrices}\label{sub:quaternary}

By a \emph{symmetric quaternary Hadamard matrix} of order $d$ we mean a symmetric
matrix $Z$ of order $d$ with entries in $\{1,-1,i,-i\}$ and $Z\overline Z=dI$.
Each matrix with such entries is uniquely of the form
\[
   Z=\tfrac{1+i}2A+\tfrac{1-i}2B
\]
with sign matrices $A$ and $B$. The matrix $Z$ is symmetric if and only if $A$ and
$B$ are, and since
$Z\overline Z=\frac12(A^2+B^2)+\frac i2(AB-BA)$, the condition $Z\overline Z=dI$
amounts to
\begin{equation}\label{eq:real}
     AB=BA,\qquad A^2+B^2=2dI .
\end{equation}
If $A$ and $B$ are symmetric sign matrices that satisfy these equations, then
$\left(\begin{smallmatrix}A&B\\B&-A\end{smallmatrix}\right)$ is a symmetric Hadamard matrix of order
$2d$. For arbitrary quaternary Hadamard matrices, this passage to real matrices is due to Cohn \cite{Coh65} and Turyn
\cite{Tur70}. The Kronecker product of two symmetric quaternary Hadamard matrices is another
one, and so we obtain the following statement.

\begin{theorem}\label{thm:products}
If there are symmetric quaternary Hadamard matrices of orders $d_1,\dots,d_k$,
then there is a symmetric Hadamard matrix of order $2d_1d_2\cdots d_k$.
\end{theorem}

We now list the factors that we use. Let $q$ be an odd prime power and $\chi$ the quadratic character
of $\F_q$, with $\chi(0)=0$. We need the standard identity
\begin{equation}\label{eq:chi}
   \sum_{t\in\F_q}\chi(x+t)\chi(y+t)=
   \begin{cases}q-1&\text{if }x=y,\\-1&\text{if }x\ne y,\end{cases}
\end{equation}
where for $x\ne y$ the substitution $z=(x+t)/(y+t)$, $t\ne-y$, turns the sum into
$\sum_{z\ne1}\chi(z)=-1$.

\begin{proposition}\label{prop:paley}
Let $q$ be a prime power.
\begin{enumerate}
\item[\textup{(a)}] If $q\equiv1\pmod4$, then there is a symmetric quaternary
Hadamard matrix of order $q+1$. More generally, a symmetric conference matrix of
order $d$ gives a symmetric quaternary Hadamard matrix of order $d$.
\item[\textup{(b)}] If $q\equiv3\pmod4$, then there is a symmetric quaternary
Hadamard matrix of order $(q+1)/2$.
\end{enumerate}
\end{proposition}

\begin{proof}
(a) A symmetric conference matrix of order $d$ is a symmetric matrix $C$ with
zero diagonal, entries $\pm1$ off the diagonal and $C^2=(d-1)I$. The matrix
$C+iI$ has the required properties, because $(C+iI)(C-iI)=C^2+I=dI$. For
$q\equiv1\pmod4$ the matrix $(\chi(x-y))_{x,y\in\F_q}$, bordered by ones with a
zero in the corner, is a symmetric conference matrix of order $q+1$ by
\eqref{eq:chi}.

(b) We write a symmetric Hadamard matrix of order $q+1$ in the form
$\left(\begin{smallmatrix}A&B\\B&-A\end{smallmatrix}\right)$, so that \eqref{eq:real} holds for $A$ and
$B$. Put $s(x)=\chi(x)$ for $x\ne0$ and $s(0)=-1$. Let $M$ be the matrix indexed by
$\F_q\cup\{\infty\}$ with entries $M_{x,y}=s(x+y)$ for $x,y\in\F_q$, and with all
entries in the row and the column of $\infty$ equal to $1$. It is a symmetric sign
matrix. The row of $x\in\F_q$ is orthogonal to that of $\infty$ because
$\sum_ys(x+y)=-1$. For $x\ne x'$ in $\F_q$ the product of the two rows is
\[
 1+\sum_{y}\chi(x+y)\chi(x'+y)-\chi(x'-x)-\chi(x-x')=1-1-0=0,
\]
since $\chi(-1)=-1$. Thus $M^2=(q+1)I$.

Let $\pi$ be the involution of $\F_q\cup\{\infty\}$ that interchanges $0$ and
$\infty$ and maps $x\ne0$ to $-1/x$. It has no fixed points because $-1$ is not a
square. Put $\varepsilon_\infty=1$ and $\varepsilon_x=s(x)$ for $x\in\F_q$. Then
\begin{equation}\label{eq:pi}
   \varepsilon_{\pi(x)}=-\varepsilon_x,\qquad
   M_{\pi(x),\pi(y)}=-\varepsilon_x\varepsilon_yM_{x,y}
\end{equation}
for all $x,y$. If $x$ and $y$ are nonzero elements of $\F_q$ with $x+y\ne0$, the
second relation follows from $-1/x-1/y=-(x+y)/(xy)$, and if $x+y=0$ both sides are
equal to $-1$. The remaining cases, in which $x$ or $y$ is $0$ or $\infty$, are
checked directly.

By the first relation in \eqref{eq:pi}, every pair $\{x,\pi(x)\}$ contains exactly
one element with $\varepsilon=1$. List these $d=(q+1)/2$ elements first and then
their images under $\pi$ in the same order, and write $M$ in blocks of order $d$.
If $\varepsilon_x=\varepsilon_y=1$, then \eqref{eq:pi} gives
$M_{\pi(x),\pi(y)}=-M_{x,y}$ and, applied to the pair $x,\pi(y)$,
$M_{\pi(x),y}=M_{x,\pi(y)}$. Consequently
\[
   M=\begin{pmatrix}A&B\\B&-A\end{pmatrix}
\]
with symmetric sign matrices $A$ and $B$, and $M^2=2dI$ becomes \eqref{eq:real}.
\end{proof}

The signed permutation behind \eqref{eq:pi} is the action of $x\mapsto-1/x$ on the projective line
over $\F_q$, which also occurs in constructions of skew matrices; see the remarks after
\cite[Theorem~4]{DKKOS}. For many of the orders $(q+1)/2$ in part (b), the tables \cite{ZKMT} contain
quaternary Hadamard matrices obtained from Paley's matrices, without a claim of symmetry.

\begin{proof}[Proof of Theorem~\ref{thm:main-products}]
The first assertion is Theorem~\ref{thm:products} with the factors of
Proposition~\ref{prop:paley}. For the second, take the factors of order
$6=5+1$ and $(q+1)/2$.
\end{proof}

\subsection{Seventy-nine orders}\label{sub:seventynine}

In addition to the factors of Proposition~\ref{prop:paley} we use six sporadic
ones. Four of them come from symmetric conference matrices, by part (a) of the
proposition:
\begin{itemize}
\item order $46$, constructed by Mathon \cite{Mat78};
\item order $86$, constructed by the author in \cite{Ver26b};
\item order $118$, taken from Kumar's collection \cite{Kum26}, where the existence
is credited to Ho;
\item order $226$, by a construction of Belevitch \cite{Bel68}. Here one takes a
skew Hadamard matrix of order $16$ whose first row consists of ones, and deletes
the first row and column of its skew-symmetric part. The resulting matrix $V$ of
order $15$ satisfies $V\one=0$ and $V^2=J-15I$, where $J$ is the all-ones matrix and
$\one$ a column of ones. The matrix $V\otimes V+I\otimes J-J\otimes I$ is then symmetric
with zero diagonal, has row sums $0$ and square $225I-J$, and bordering it by ones with a zero in
the corner gives the conference matrix.
\end{itemize}
The other two, of orders $206$ and $470$, are based on a construction of Kumar \cite{Kum26b}, which
goes back to Kiyasu and Yamada; see \cite[Theorem~13]{DKKOS}. For a prime power $q\equiv5\pmod8$ and a
skew Hadamard matrix of order $(q+3)/2$ it gives a symmetric quaternary Hadamard matrix of order
$2(q+2)$. We use it for $q=101$. The prime $q=233$ is congruent to $1$ modulo $8$, so that the theorem
does not apply, but the array in \cite{Kum26b} can be adapted. It contains the core $S$ of the skew
matrix, which is obtained in the same way as $V$ above, in two blocks with the terms $-S\otimes J_2$
and $S\otimes J_2=-S\tr\otimes J_2$, where $J_2$ is the all-ones matrix of order $2$. We replaced $S$ by
the core of order $117$ of the conference matrix of order $118$, which is symmetric, and took
$-S\otimes J_2$ in both blocks. We verified \eqref{eq:real} directly for the resulting matrices $A$
and $B$.

\begin{theorem}\label{thm:seventynine}
There are symmetric Hadamard matrices of the $79$ orders listed in
Tables~\ref{tab:masks} and~\ref{tab:products}.
\end{theorem}

\begin{proof}
Table~\ref{tab:masks} contains eleven orders, which are obtained from
Theorem~\ref{thm:sym-masks} and the masks in Appendix~\ref{app:masks}.
Table~\ref{tab:products} contains $70$ orders $2de$, each given with two factors of
orders $d$ and $e$, to which Theorem~\ref{thm:products} applies. In the table $P_q$ and $T_q$ are the
factors of orders $(q+1)/2$ and $q+1$ from Proposition~\ref{prop:paley}, $C_d$ stands for a sporadic
conference matrix of order $d$, and $K_{101}$ and $K_{233}$ are the two factors of orders $206$ and
$470$. For example, $T_{13}$ and $P_{67}$ give $2\cdot14\cdot34=952$. The orders
$1672$ and $4104$ occur in both tables, so that the total is $11+70-2=79$.
\end{proof}

\begin{table}[!ht]
\centering
\small
\setlength{\tabcolsep}{4pt}
\renewcommand{\arraystretch}{1.14}
\begin{tabular}{@{}rl@{\quad}rl@{\quad}rl@{\quad}rl@{\quad}rl@{\quad}rl@{}}
\toprule
$n$ & Factors & $n$ & Factors & $n$ & Factors & $n$ & Factors & $n$ & Factors & $n$ & Factors\\
\midrule
\entry{952}{T_{13}}{P_{67}} & \entry{2952}{T_{5}}{P_{491}} & \entry{4712}{T_{37}}{T_{61}} & \entry{6232}{T_{37}}{P_{163}} & \entry{7368}{T_{5}}{T_{613}} & \entry{8632}{T_{25}}{P_{331}}\\
\entry{1672}{P_{43}}{T_{37}} & \entry{3224}{T_{25}}{T_{61}} & \entry{4840}{P_{19}}{T_{241}} & \entry{6280}{P_{19}}{T_{313}} & \entry{7416}{T_{5}}{T_{617}} & \entry{9064}{P_{43}}{K_{101}}\\
\entry{1704}{T_{5}}{P_{283}} & \entry{3304}{T_{13}}{C_{118}} & \entry{5032}{P_{67}}{T_{73}} & \entry{6536}{T_{37}}{C_{86}} & \entry{7672}{T_{13}}{P_{547}} & \entry{9144}{T_{5}}{T_{761}}\\
\entry{1960}{P_{19}}{T_{97}} & \entry{3640}{P_{19}}{T_{181}} & \entry{5096}{T_{13}}{T_{181}} & \entry{6760}{P_{19}}{T_{337}} & \entry{7752}{T_{5}}{P_{1291}} & \entry{9160}{P_{19}}{T_{457}}\\
\entry{1992}{T_{5}}{P_{331}} & \entry{3800}{P_{19}}{P_{379}} & \entry{5512}{T_{25}}{P_{211}} & \entry{6808}{C_{46}}{T_{73}} & \entry{7784}{T_{13}}{T_{277}} & \entry{9272}{T_{37}}{T_{121}}\\
\entry{2024}{P_{43}}{C_{46}} & \entry{3880}{P_{19}}{T_{193}} & \entry{5544}{T_{5}}{T_{461}} & \entry{6920}{P_{19}}{P_{691}} & \entry{7912}{C_{46}}{C_{86}} & \entry{9400}{P_{19}}{K_{233}}\\
\entry{2200}{P_{19}}{T_{109}} & \entry{4104}{T_{5}}{P_{683}} & \entry{5560}{P_{19}}{T_{277}} & \entry{6952}{P_{43}}{T_{157}} & \entry{7944}{T_{5}}{T_{661}} & \entry{9688}{T_{13}}{P_{691}}\\
\entry{2296}{T_{13}}{P_{163}} & \entry{4120}{P_{19}}{K_{101}} & \entry{5576}{P_{67}}{P_{163}} & \entry{7176}{T_{25}}{T_{137}} & \entry{7960}{P_{19}}{T_{397}} & \entry{9880}{T_{25}}{P_{379}}\\
\entry{2392}{T_{25}}{C_{46}} & \entry{4152}{T_{5}}{P_{691}} & \entry{5768}{T_{13}}{K_{101}} & \entry{7224}{T_{5}}{T_{601}} & \entry{8024}{P_{67}}{C_{118}} & \entry{9944}{P_{43}}{C_{226}}\\
\entry{2440}{P_{19}}{T_{121}} & \entry{4216}{P_{67}}{T_{61}} & \entry{5800}{P_{19}}{T_{289}} & \entry{7240}{P_{19}}{T_{361}} & \entry{8136}{T_{5}}{T_{677}} & \entry{9960}{T_{5}}{T_{829}}\\
\entry{2728}{P_{43}}{T_{61}} & \entry{4600}{P_{19}}{T_{229}} & \entry{5848}{P_{67}}{C_{86}} & \entry{7304}{P_{43}}{P_{331}} & \entry{8296}{P_{67}}{T_{121}} & &\\
\entry{2760}{T_{5}}{T_{229}} & \entry{4648}{T_{13}}{P_{331}} & \entry{6120}{T_{5}}{T_{509}} & \entry{7336}{T_{13}}{P_{523}} & \entry{8536}{P_{43}}{T_{193}} & &\\
\bottomrule
\end{tabular}
\caption{The $70$ products $n=2de$, in increasing order down each column. The factors $P_q$, $T_q$,
$C_d$ and $K_q$ have the orders $(q+1)/2$, $q+1$, $d$ and $2(q+2)$.}
\label{tab:products}
\end{table}

All six sporadic factors are contained in the ancillary files in the form of pairs
$A,B$, so that \eqref{eq:real} can be checked without reference to their
origin.

In the survey \cite{DKKOS} there are $666$ open orders up to $10\,000$ for symmetric
matrices, of which $483$ are congruent to $4$ modulo $8$ and $183$ are divisible by $8$.
All orders of Theorem~\ref{thm:seventynine} belong to the second group. Ordinary Hadamard
matrices are known for all multiples of $8$ up to $10\,000$; see \cite[Table~5]{EKLO}. A published table
claims symmetric Hadamard matrices of orders $428$ and $1100$, and doubling them would give four of
our orders, namely $1712$, $3424$, $6848$ and $2200$. As explained in \cite[Section~4]{DKKOS}, this claim
rests on a corollary that was later corrected, and the orders $428$ and $1100$ are open.

\begin{remark}\label{rem:problem4}
Problem~4 of \cite{DKKOS} asks for symmetric Hadamard matrices of order $3(q+1)$
for prime powers $q\equiv3\pmod8$, the smallest open case being
$852=3(283+1)$. The matrices of order $6(q+1)$ in Theorem~\ref{thm:main-products} have twice this
order and do not answer the question.
\end{remark}

\section{Verification}\label{sec:verification}

The proofs rely on the following finite data: the four matrices of order $16$ in
Table~\ref{tab:seeds}, the masks in Appendix~\ref{app:masks} and in Examples~\ref{ex:1103}
and~\ref{ex:509203}, and the six sporadic factors of Section~\ref{sub:seventynine}. The ancillary
files that accompany the paper contain these data in machine-readable form, together with programs that
check them. The program \file{check\_paper.py} reads the printed data directly from the \LaTeX\ source
of this article and verifies all properties that are used in the proofs, and \file{masks.py} verifies
the masks for $v=1103$ and $v=509203$. With \file{symmetric.py} one can write out a symmetric Hadamard
matrix for each of the $79$ orders of Theorem~\ref{thm:seventynine}, and \file{verify\_matrix.cpp}
checks the symmetry and the orthogonality of all pairs of rows. As a further test, \file{pairs.py}
builds amicable pairs of orders up to $2^{12}\cdot7=28672$ from the formulas of Section~\ref{sec:skew}.
Finally, \file{small\_orders.py} carries out the search for orders $2$, $4$ and $8$ that is mentioned
after Lemma~\ref{lem:seeds}. None of the theorems depends on this search; it proves the statement in
Section~\ref{sec:questions} that the order $16$ is optimal for $r=1$.

The main results have also been formalized in the proof assistant Lean~4 with the library
Mathlib~\cite{Mat20}. The formal proofs cover the existence statements of
Theorems~\ref{thm:main-skew}, \ref{thm:main-sym}, \ref{thm:main-products}, \ref{thm:products}
and~\ref{thm:seventynine} and of Proposition~\ref{prop:paley} for prime powers, and the amicable pairs
of orders $2^8\cdot401$ and $2^{16}\cdot1103$ in Section~\ref{sub:exponents}. They depend only on the
three standard axioms of Lean. The other examples in that section, the search for smaller matrices and
all comparisons with the literature are not part of the formalization. The Lean sources are included in
the ancillary files.

\section{Questions}\label{sec:questions}

\begin{problem}
For given $r\ge1$, what is the smallest power of two $D$ such that there are matrices
$N,E,L_1,\dots,L_r$ of order $D$ with the properties (a)--(c) of Lemma~\ref{lem:blocks}?
\end{problem}

The lemma shows that $D=16^r$ is possible, and for $r=1$ this is optimal by the search mentioned after
Lemma~\ref{lem:seeds}. On the other hand, real matrices with the properties (b) and (c) alone exist if and
only if $D$ is divisible by $2^{r+1}$. To see this, let such matrices be given. Then $D>1$, since
$L_1\ne0$ and $L_1^2=0$. Because of $L_i^2=0$, the matrices $Q_i=L_iL_i\tr/(2D)$ and
$I-Q_i=L_i\tr L_i/(2D)$ are complementary orthogonal projections. The $Q_i$ commute with each other and
with $N$, and the invertible matrix $L_i+L_i\tr$ interchanges the two eigenspaces of $Q_i$ and commutes
with $Q_j$ for $j\ne i$. Hence all $2^r$ joint eigenspaces of $Q_1,\dots,Q_r$ have the same dimension, and
this dimension is even because $N$ maps each of them into itself and $N^2=-(D-1)I$. Conversely, for
$D=2^{r+1}$ one can take the matrices $E,L_1,\dots,L_r$ of Lemma~\ref{lem:sym-blocks} and
$N=\frac{\sqrt{D-1}}D\,XX'$ with $X$ and $X'$ as in the proof of that lemma, and for multiples of $2^{r+1}$
one takes Kronecker products with identity matrices and rescales. For $D=2^{r+1}$ these matrices violate
only the condition that $I+N$ is a sign matrix.

A smaller order would improve
Theorem~\ref{thm:main-skew}, and it is also needed for new results at small orders. None of the open
skew orders up to $10\,000$ can be obtained from Theorem~\ref{thm:skew-masks}, even with the smallest
number of masks that \eqref{eq:squares} allows.

\begin{problem}
Is there a constant $c$ such that for every odd number $v$ there is a skew Hadamard matrix of order
$2^cv$? By Remark~\ref{rem:bsc} the base sequence conjecture implies that $c=16$ has this property.
The corresponding question for ordinary Hadamard matrices is Problem~13 of \cite{EKLO}.
\end{problem}

\begin{problem}
All $79$ symmetric orders of Theorem~\ref{thm:seventynine} are divisible by $8$. Is there a
construction of a similar kind for symmetric Hadamard matrices of orders congruent to $4$
modulo $8$?
\end{problem}

Our two constructions give such orders only in special cases. A quaternary Hadamard matrix of order $d>1$ has even
order, because the inner product of two rows is a sum of $d$ numbers $\pm1,\pm i$ and vanishes.
Therefore the order $2d_1\cdots d_k$ in Theorem~\ref{thm:products} is divisible by $8$ as soon as two of the
factors are greater than $1$. Moreover,
Theorem~\ref{thm:sym-masks} gives an order $4v$ with $v>1$ only if there is a single mask for $v$, in
which case $(v-1)/2$ is a square by \eqref{eq:squares}.

\section*{Acknowledgments}

The author used OpenAI's Codex and Anthropic's Claude for the computer searches, the development of
the proofs, the programs, the formalization in Lean and the writing of this article. The author has
reviewed everything and takes full responsibility for the content.

\appendix

\section{Masks for Table~\ref*{tab:masks}}\label{app:masks}

Each word describes $r\le4$ ternary sequences of length $a=(v-1)/2$ in the notation of
Section~\ref{sub:sequences}. Their autocorrelation is $a\delta$, so that they give $r$ masks
for $v$ by Lemma~\ref{lem:masks}(a). Long words are continued in the next line.

{\small
\begin{longtable}{@{}r@{\quad}l@{}}
\toprule
$v$ & word\\
\midrule
\endhead
\bottomrule
\endfoot
107 & \texttt{BBBBbBBbbBbBbBbbBbBBBbbBBBaaaAAaaaAaAAAAAaAaaAAaAAAAC}\\[2pt]
179 & \texttt{AAAAAAAAAAaAaaaAaaAAAAaaaaAAaABBBbbBBBbBBBbbBbBBbBbBbBBbbBbCDdCDcddcDcdD}\\*
    & \texttt{dDCCCcdcDCCDcdcCc}\\[2pt]
209 & \texttt{BBBBbBBbbBbBbBbbBbBBBbbBBBbbbBBbbbBbBBBBBbBbbBBbBBBBaaaaAaaAAaAaAaAAaAaa}\\*
    & \texttt{aAAaaaaaaAAaaaAaAAAAAaAaaAAaAAAA}\\[2pt]
251 & \texttt{AAAAaAaAaAAAAaaaaAAAaaAAAaaAaaAaaAaaAAAaAABBBBbBbBbBbBBbBbbbbbbBBbBbbBbb}\\*
    & \texttt{BbbbBBbbBBbCCdCdcCdCDCdDCCDccCCdcdDDDCddCCdCdCddcDcDc}\\[2pt]
269 & \texttt{AAAAaAaAAaAaAaaaaAAaaaaAaAAaAAaaAABBBbbBBBBbBBBBBBBbbBBbBbBBBBbBbbbCCCcc}\\*
    & \texttt{cCcccCccCCccCCCCCcCcccCcCCcCcDdddDDDdDddDDdDdDDddDdddDdDDDDDDd}\\[2pt]
283 & \texttt{AAAbaaabAabBBbaABAaaBAaBAAABaBBaBaBABAbaBbABAaACCCdcccdCcdDDdcCDCccDCcDc}\\*
    & \texttt{ccdCddCdCdcdcDCdDcdcCcabBabbBaBbAaaAbBAbbbABBBDdDcDCcdCDcDcdcdccdcDDD}\\[2pt]
311 & \texttt{AAAAaAAaaAAAaAaBABAbAbABababaBACCCCcCCccCCCcCcDCDCdCdCDcdcdcDCaaaaAaaAAa}\\*
    & \texttt{aaAaAbABAbAbABababaBACCCCcCCccCCCcCcDcdcDcDcdCDCDCdcabBbBBBbbBBbBBBBDcdC}\\*
    & \texttt{dCdcDCDCDcD}\\[2pt]
513 & \texttt{BBbBbbbBbbBbbbbBbbBbBBBbbbBbbbbBbbBbBBBbBBbBBBBbbbBbBBBbbbBbbbbBbbBbBBBb}\\*
    & \texttt{BBbBBBBbBBbBbbbBBBbBBBBbbbBbBBBbBBbBBBBbbbBbBBBbbbBbbbbBaaAaAAAaAAaAAAAa}\\*
    & \texttt{AAaAaaaAAAaAAAAaAAaAaaaAaaAaaaaAAAaAaaaAAAaAAAAaaaAaAAAaAAaAAAAaAAaAaaaA}\\*
    & \texttt{AAaAAAAaaaAaAAAaAAaAAAAaaaAaAAAaaaAaaaaA}\\[2pt]
523 & \texttt{ACCCCcCCccCcCcCccCcCCCccCCCCCCCcCCccCcCcCccCcCCCccCCCccccCccCCcCcCcCCcCc}\\*
    & \texttt{ccCCcccBBBBbBBbbBbBbBbbBbBBBbbBBBCCCccCCCcCcccccCcCCccCccccBBBBbBBbbBbBb}\\*
    & \texttt{BbbBbBBBbbBBBCCCccCCCcCcccccCcCCccCccccBBBbbBBBbBbbbbbBbBBbbBbbbbbbbBBbb}\\*
    & \texttt{bBbBBBBBbBbbBBbBBBBbbbBBbbbBbBBBBBbBbbBBbBBBB}\\
\end{longtable}}

\end{document}